\documentclass[12pt,reqno]{amsart}

\usepackage[a4paper,left=0.8in,right=0.8in,top=0.8in,bottom=0.85in]{geometry}
\usepackage{amsmath,amssymb,amsfonts,amsthm,mathrsfs}
\usepackage{mathtools}
\usepackage{xcolor}
\usepackage[numbers,sort&compress]{natbib}
\usepackage[colorlinks=true,linkcolor=blue,citecolor=blue,urlcolor=blue]{hyperref}
\usepackage[nameinlink,capitalise]{cleveref}
\allowdisplaybreaks
\numberwithin{equation}{section}
\usepackage{tikz}
\usetikzlibrary{arrows.meta}
\newtheorem{theorem}{Theorem}[section]
\newtheorem{lemma}[theorem]{Lemma}
\newtheorem{proposition}[theorem]{Proposition}

\newtheorem{remark}[theorem]{Remark}
\newtheorem{definition}[theorem]{Definition}

\newcommand{\R}{\mathbb{R}}
\newcommand{\Rn}{\mathbb{R}^n}

\newcommand{\PV}{\operatorname{P.V.}}
\newcommand{\Jp}{J_p}

\begin{document}

\title[Monotonicity and Liouville theorems]{Monotonicity and Liouville Theorems for Indefinite Fractional $p$-Laplacian Equations}

%%%%%%%%%%%%%%%%%%%%%%%%%%%%%%%%%%%%%%%%%%%%%%%%%%%%%%%%%%%%%%%%%%%%%%%%%%%%%%%%%%%%%%%%%%%%%%%

% \author[A.~Biswas]{A.~Biswas}
% \address[A.~Biswas]{Department of Mathematics, Indian Institute of Science Education and Research (IISER) Pune, India}
% \email{anup@iiserpune.ac.in}

\author[L. ~ Sharma]{Lovelesh Sharma}
\address[L.~Sharma]{Department of Mathematics, Indian Institute of Science Education and Research (IISER) Pune, India}
\email{slovelesh.96@gmail.com, lovelesh.sharma@iiserpune.ac.in}

%%%%%%%%%%%%%%%%%%%%%%%%%%%%%%%%%%%%%%%%%%%%%%%%%%%%%%%%%%%%%%%%%%%%%%%%%%%%%%%%%%%%%%%%%%%%%%%%%%

\subjclass[2020]{35R11, 35B53, 35J92}
\keywords{Fractional $p$-Laplacian, indefinite nonlinearity, Liouville theorem, monotonicity, moving planes, viscosity solutions}
% ----------------------------------------
\begin{abstract}
We study positive bounded local weak solutions of
\[
(-\Delta)^s_pu=f(x_1)g(u) \qquad \text{in } \R^n,
\] where $0<s<1$ and $p>2$. We establish a reflected comparison principle on strips using sup and inf convolutions and the method of moving planes. This allows us to work with $C^1$ solutions rather than assuming $C^{1,1}_{\rm loc}$ regularity.  Finally, we prove a Liouville theorem by weak comparison with the first eigenfunction when $f(t)\to+\infty$ as $t\to+\infty$ and either $g$ has suitable growth near zero or the solution is nondecreasing in the $x_1$-direction.
\end{abstract}
% ----------------------------------------
\maketitle

%%%%%%%%%%%%%%%%%%%%%%%%%%%%%%%%%%%%%%%%%%%%%%%%%%%%%%%%%%%%%%%%%%%%%%%%%%%%%%%%%%%%%%%%%%%%%%%%%%%%%%%%%%%%%%%%%%%%%%%%%%

\section{Introduction and main results}
The existence and nonexistence of positive solutions in the whole space are important questions in the study of elliptic equations. These questions become more difficult when a coefficient in the equation can change sign. Such equations are often called indefinite elliptic equations. Liouville theorems for these problems are useful in their own right and also help in obtaining a priori bounds for solutions in bounded domains. In the local case, Berestycki, Capuzzo-Dolcetta and Nirenberg \cite{BCN1994} studied indefinite elliptic equations and related Liouville theorems. In the fractional case, Barrios, Del Pezzo, Garc\'ia-Meli\'an and Quaas \cite{BDGQ2017} proved a Liouville theorem and used it to study the existence in bounded domains. Chen, Li and Zhu \cite{CLZ2019} proved nonexistence of positive bounded solutions for a class of equations involving the fractional Laplacian and an increasing spatial coefficient.

In this paper, we study a related problem for the fractional $p$-Laplacian with $p>2$. In particular, we are interested in how the dependence of the coefficient on $x_1$ affects comparison, monotonicity and nonexistence of solutions. For $0<s<1$ and $1<p<\infty$, the fractional $p$-Laplacian is defined by 
\begin{equation*}
(-\Delta)^s_pu(x) = C_{n,s,p}\,\PV\int_{\R^n} \frac{\Jp(u(x)-u(y))}{|x-y|^{n+sp}}\,dy, \qquad
\Jp(t):=|t|^{p-2}t,
\end{equation*}
where $C_{n,s,p}>0$ is a normalization constant. We consider the equation
\begin{equation}\label{eq1}
(-\Delta)^s_pu(x)=f(x_1)g(u(x)), \qquad x=(x_1,x')\in\R^n,
\end{equation}
where $f$ and $g$ satisfy the assumptions
\textbf{(F1)} and \textbf{(F2)}, stated below. A natural question is whether these assumptions imply that the solution is nondecreasing in the $x_1$-direction. Another question is whether positive bounded solutions can exist when $f(t)\to+\infty$ as $t\to+\infty$.

The method of moving planes is one of the main tools for studying symmetry and monotonicity of solutions. For local elliptic equations, this method was developed in the classical works of Gidas, Ni and Nirenberg \cite{GNN1979} and Berestycki and Nirenberg \cite{BN1991}. In the nonlocal case, Chen, Li and Li \cite{CLL2017} developed a direct moving-plane method for the fractional Laplacian. Jarohs and Weth \cite{JW2016} studied symmetry of weak solutions by using maximum principles for antisymmetric functions. Chen and Li \cite{ChenLi2018} extended the direct method to the fractional $p$-Laplacian. Wu and Niu \cite{WuNiu2019} obtained a narrow-region principle and studied symmetry and nonexistence in a ball and a half-space, respectively. We also refer to Chen and Wu \cite{ChenWu2019} for a maximum principle in unbounded domains and a Liouville theorem for fractional $p$-harmonic functions.

Two papers are especially relevant to our problem. Wang and Yang \cite{WangYang2020} considered the equation $(-\Delta)^s_pu=x_1u^{p-1}$. They used the direct moving-plane method to study monotonicity and nonexistence. Their monotonicity theorem assumes $C^{1,1}_{\rm loc}$ regularity and distinct uniform limits of the solutions in the $x_1$-directions. More recently, Wang and Wu \cite{WangWu2026} studied equations involving the mixed operator $(-\Delta)^s-\Delta$ with a general nonlinearity of the form $f(x_1)g(u)$. They obtained monotonicity and Liouville results without prescribing directional limits. Their proof of nonexistence makes use of the first eigenfunction of a related Dirichlet problem.

There are two main difficulties in adapting these arguments to our setting. First, the fractional $p$-Laplacian is nonlinear for $p>2$. Thus, the difference of the operators applied to two functions cannot, in general, be written as the same operator applied to their difference. Also, $J_p'(0)=0$, so the estimates available for the linear fractional Laplacian do not directly apply. Second, in an unbounded domain a negative infimum of the reflected difference need not be attained. A sequence approaching this infimum may go to infinity, where local regularity alone is not enough to control the estimates uniformly.

%%%%%%%%%%%%%%%%%%%%%%%%%%%%%%%%%%%%%%%%%%%%%%%%%%%%%%%%%%%%%%%%%%%%%%%%%%%%%%%%%%%
We develop the moving-plane argument under the regularity assumption
\begin{equation}\label{eq2}
u\in C^1(\R^n)\cap L^\infty(\R^n)\cap\mathcal L_{sp}^{p-1}(\R^n),
\end{equation}
which is weaker than requiring $C^{1,1}_{\rm loc}$ regularity. Since the principal value integral defining the operator may not exist at every point for a $C^1$ function, we work with local weak solutions. The regularity of weak solutions has been studied extensively; see Di Castro, Kuusi and Palatucci \cite{DKP2014}, Iannizzotto, Mosconi and Squassina \cite{IMS}, and Brasco, Lindgren and Schikorra \cite{BLS2018}. Recent advances in the H\"older, Lipschitz and higher regularity
of solutions can be found in \cite{GarainLindgren2024,BiswasTopp2025,BiswasSen2025, GiovagnoliJesusSilvestre2025}.
Minimum and comparison principles for weak solutions of fractional $p$-Laplacian equations can be found in \cite{DPQ2017,Jarohs2018}.

To overcome the lack of pointwise regularity, we first use the relation between weak and viscosity solutions established in \cite{KKL19,BM21}. We then use sup and inf convolutions together with the perturbation method of Biswas, Roy and Sen \cite{BiswasRoySen}. This makes it possible to evaluate the regularized functions at suitable contact points. However, the regularized functions are no longer exact reflections of each other. We therefore estimate the error caused by this regularization and control it using uniform continuity. Uniform continuity also prevents a sequence approaching a fixed negative infimum from getting arbitrarily close to the reflecting plane. The main step in this argument is a reflected comparison principle on strips (Lemma~\ref{lem4}). The strips may be unbounded in the remaining spatial directions. We assume that the coefficient of the reflected difference is nonnegative wherever this difference is negative. The proof does not require any directional limits of the solution.

%%%%%%%%%%%%%%%%%%%%%%%%%%%%%%%%%%%%%%%%%%%%%%%%%%%%%%%%%%%%%%%%%%

\vspace{0.2cm}

\noindent Since every $C^1$ function is locally Lipschitz, the regularity \eqref{eq2} implies $u\in W_{\rm
loc}^{s,p}(\R^n)$.
%%%%%%%%%%%%%%%%%%%%%%%%%%%%%%%%%%%%%%%%%%%%%%%%%%%%%%%%%%%%%%%%%%%%%%%%%%%%%%%%%%%%%%%%%%%%%%%%%%%%%%%%%%%%%%%%%%%%%%%%%
Throughout the paper we assume:

\noindent
\textbf{(F1)} $f\in C(\R)$ is strictly increasing.

\medskip
\noindent
\textbf{(F2)} $g:[0,\infty)\to[0,\infty)$ is locally Lipschitz and nondecreasing, with
\(
g(0)=0, g(t)>0~\text{for }t>0.
\)

\vspace{0.2cm} 

%%%%%%%%%%%%%%%%%%%%%%%%%%%%%%%%%%%%%%%%%%%%%%%%%%%%%%%%%%%%%%%%%%%%%%%%%%%%%%%%%%%%%%%%%%%%%%%%%%%%%%%%%%%

\noindent We define the tail space
\begin{equation*}
\mathcal L_{sp}^{p-1}(\R^n) := \left\{ u\in L_{\rm loc}^{p-1}(\R^n):
\int_{\R^n}\frac{|u(x)|^{p-1}}{1+|x|^{n+sp}}\,dx<\infty \right\}.
\end{equation*}
\begin{definition}
A function $u\in W_{\rm loc}^{s,p}(\R^n)\cap\mathcal L_{sp}^{p-1}(\R^n)$ with $u\geq0$ a.e.  and $f(x_1)g(u)\in L_{\rm loc}^1(\Rn)$ is called a local weak
solution of \eqref{eq1} if
\begin{align*}
\frac{C_{n,s,p}}{2} \int_{\R^n}\int_{\R^n} \frac{\Jp(u(x)-u(y))(\phi(x)-\phi(y))}
{|x-y|^{n+sp}}\,dx\,dy = \int_{\R^n}f(x_1)g(u(x))\phi(x)\,dx
\end{align*}
for every $\phi\in C_c^\infty(\R^n)$.
Local weak subsolutions and supersolutions are defined by replacing the equality with $\leq$ and $\geq$, respectively, for every nonnegative $\phi\in C_c^\infty(\Rn)$.
\end{definition}
%%%%%%%%%%%%%%%%%%%%%%%%%%%%%%%%%%%%%%%%%%%%%%%%%%%%%%%%%%%%%%%%%%%%%%%%%%%%%%%%%%%%%

\noindent For the application of the moving-plane method, we consider the same directional-limit setting as in \cite[Theorem~1.4]{WangYang2020}. These limits allow us to control the reflected difference far to the left of a fixed plane. They also give uniform continuity for continuous bounded local weak solutions by the interior H\"older estimate; see Proposition~\ref{propUC}. We assume
\begin{equation}\label{eq3}
\lim_{x_1\to-\infty}u(x_1,x')=\alpha, \qquad \lim_{x_1\to+\infty}u(x_1,x')=\beta, \quad
0\leq \alpha<\beta,
\end{equation}
where both limits are uniform in $x'\in\R^{n-1}$.
%%%%%%%%%%%%%%%%%%%%%%%%%%%%%%%%%%%%%%%%%%%%%%%%%%%%%%%%%%%%%%%%%%%%%%%%%%%%%%%%%%%%%%%%%%%%%%%%%%%%%%%%%%%%%%%%%%%%%%
\noindent For $\lambda\in\R$, set
\begin{equation}\label{eq5}
T_\lambda:=\{x_1=\lambda\}, \qquad \Sigma_\lambda:=\{x_1<\lambda\}, \qquad
x^\lambda:=(2\lambda-x_1,x'),
\end{equation}
and define
\begin{equation}\label{eq6}
u_\lambda(x):=u(x^\lambda), \qquad w_\lambda(x):=u_\lambda(x)-u(x).
\end{equation}
\begin{figure}[ht]
\centering
\begin{tikzpicture}[scale=1.15,>=Latex]

% Shaded narrow region
\fill[blue!8] (-1.5,-2.0) rectangle (0,2.0);

% Horizontal x_1-axis
\draw[->] (-4.8,0) -- (4.8,0) node[right] {$x_1$};

% Moving plane T_lambda
\draw[blue!75!black,thick] (0,-2.2) -- (0,2.2);
\node[above,blue!75!black] at (0,2.2) {$T_\lambda$};

% Left boundary of the narrow strip
\draw[blue!60!black,dashed] (-1.5,-2.0) -- (-1.5,2.0);
\node[below] at (-1.5,-2.0) {$x_1=\lambda-\ell$};

% Labels for regions
\node at (-3.1,1.5) {$\Sigma_\lambda$};
\node[blue!75!black,align=center,font=\small]
at (-0.75,-1.45) {narrow\\region};

% Point x and reflected point
\fill[red!80!black] (-0.9,0.75) circle (2pt);
\node[above left,red!80!black] at (-0.9,0.75) {$x$};

\fill[red!80!black] (0.9,0.75) circle (2pt);
\node[above right,red!80!black] at (0.9,0.75) {$x^\lambda$};

% Reflection segment
\draw[red!70!black,dashed,<->]
(-0.85,0.75) -- (0.85,0.75);

% Mark lambda
\draw (0,0.10) -- (0,-0.10);
\node[below right] at (0,-0.10) {$\lambda$};

% Mark lambda - ell
\draw (-1.5,0.10) -- (-1.5,-0.10);

% Width ell
\draw[blue!75!black,<->] (-1.5,-0.75) -- (0,-0.75);
\node[below,blue!75!black] at (-0.75,-0.75) {$\ell$};

% Moving direction
\draw[->,thick,green!45!black]
(0.5,-1.55) -- (2.2,-1.55);
\node[below,green!45!black] at (1.35,-1.55)
{moving direction};

\end{tikzpicture}
\caption{Geometry of the moving-plane argument.}
\label{fig1}
\end{figure}
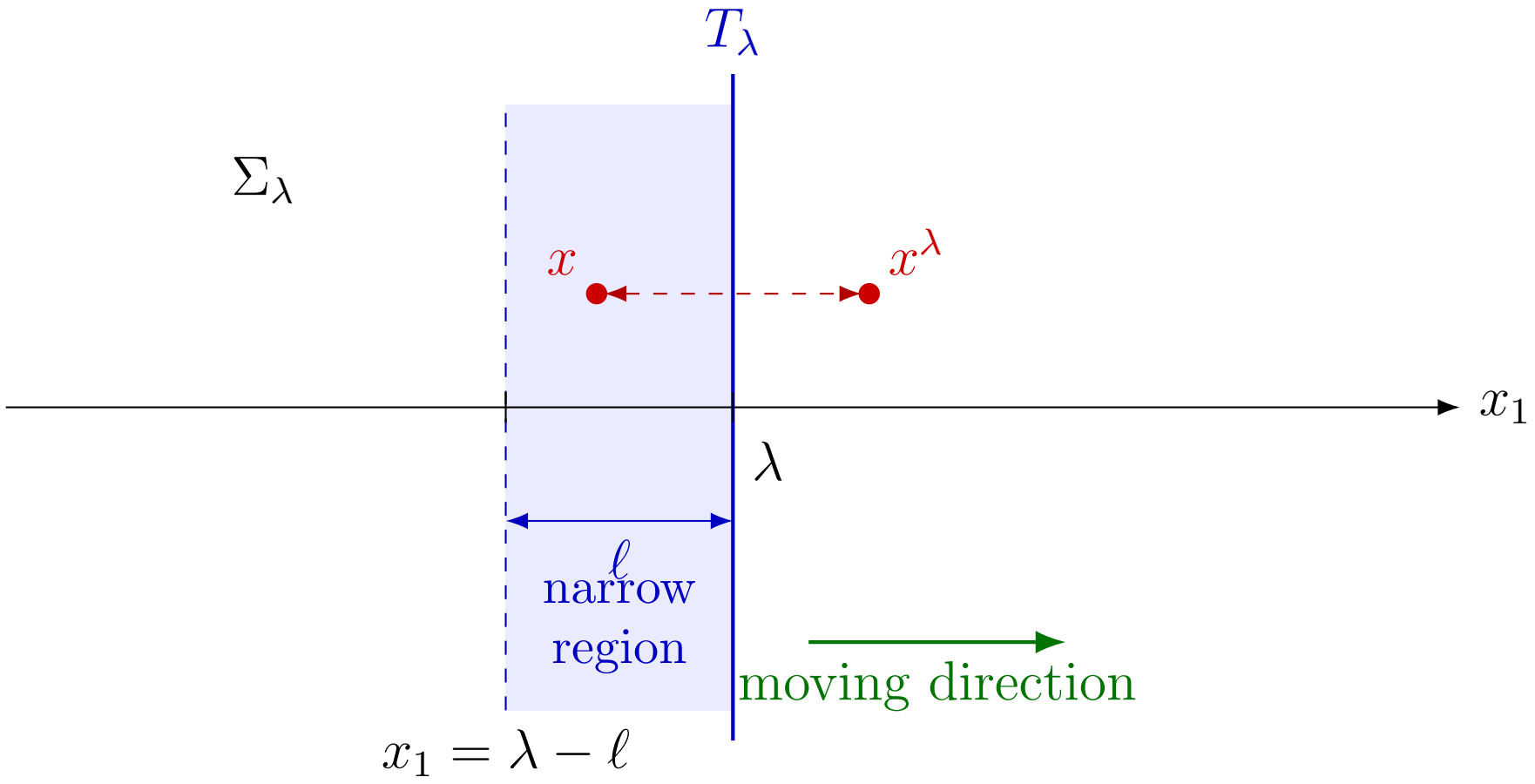
%%%%%%%%%%%%%%%%%%%%%%%%%%%%%%%%%%%%%%%%%%%%%%%%%%%%%%%%%%%%%%%%%%%%%%%%%%%%%%%%%%%%%%%%%%%%%%%%%%%%%%%%%%

We also prove a Liouville theorem without imposing the directional limits in \eqref{eq3}. When $f(t)\to+\infty$ as $t\to+\infty$, we compare the solution with a translated first Dirichlet eigenfunction of the fractional $p$-Laplacian (see \cite{BrascoParini2016} for the eigenvalue problem). We assume either that $g(t)/t^{p-1}$ has a positive lower bound near zero or that the solution is nondecreasing in the $x_1$-direction. Each assumption gives the lower bound needed for the comparison. The proof uses only the weak formulation and does not require the operator to be defined pointwise.

%%%%%%%%%%%%%%%%%%%%%%%%%%%%%%%%%%%%%%%%%%%%%%%%%%%%%%%%%%%%%%%%%%%%%%%%%%%%%%%%%%%%%%%%%%%%%%%%%%%%%%%%%%%%%%%%%%%%%%%%%%%

Our main results are as follows:
\begin{theorem}\label{thm1}
Let $0<s<1$ and $p>2$. Assume that $u\in C^1(\R^n)\cap L^\infty(\R^n)\cap\mathcal
L_{sp}^{p-1}(\R^n)$ is a positive local weak solution of \eqref{eq1}. If
\textbf{(F1)}-\textbf{(F2)} and \eqref{eq3} hold, then
\[
w_\lambda(x)=u(x^\lambda)-u(x)\ge0\qquad\text{in }\Sigma_\lambda\quad\text{for every }\lambda\in\R.
\]
Consequently, $u$ is nondecreasing in the $x_1$-direction. If, in addition, $sp<p-1$, then
\(
w_\lambda(x)>0~~\text{in }~~\Sigma_\lambda~~\text{for every }\lambda\in\R.
\)
Consequently, $u$ is strictly increasing in the $x_1$-direction.
\end{theorem}
%%%%%%%%%%%%%%%%%%%%%%%%%%%%%%%%%%%%%%%%%%%%%%%%%%%%%%%
\begin{theorem}\label{thm2}
Let $0<s<1$, $p>2$, and assume \textbf{(F1)}-\textbf{(F2)}. Suppose that
\begin{equation}\label{eq4}
\lim_{t\to+\infty}f(t)=+\infty.
\end{equation} Then the following assertions hold:

\noindent \textup{(i)} If
$\displaystyle\liminf_{t\to0^+}
\frac{g(t)}{t^{p-1}}>0$, then \eqref{eq1} admits no positive bounded continuous local weak solution.

\noindent \textup{(ii)} Equation \eqref{eq1}
admits no positive bounded continuous local weak
solution that is nondecreasing in the $x_1$-direction.
\end{theorem}

\begin{remark}\label{rem1}
Condition \textbf{(F1)} does not assume a sign for $f$. However, the positive right limit in
\eqref{eq3} forces $f(t)<0$ for all $t\in\R$, as proved in Section~\ref{sec3}. 
\end{remark}

%%%%%%%%%%%%%%%%%%%%%%%%%%%%%%%%%%%%%%%%%%%%%%%%%%%%%%%%%%%%%%%%%%%%%%%%%%%%%%%%%%%%%%%%%%%%%%%%%%%%%%%%%%%%
\textbf{The paper is organized as follows:} Section~\ref{sec1} gives the preliminary estimates. Section~\ref{sec2} establishes the reflected comparison principle. Section~\ref{sec3} studies monotonicity under the directional limits. Section~\ref{sec4} proves the Liouville theorem.

% ----------------------------------------
\section{Preliminary results}\label{sec1}
In this section, we collect some preliminary results and establish the regularization and perturbation estimates needed in the moving-plane argument.
%%%%%%%%%%%%%%%%%%%%%%%%%%%%%%%%%%%%%%%%%%%%%%%%%%%%%%%%%%%%%%%%%%%%%%%%%%%%%%%%%%%%%%%%%%%%%%%%%%%%%%%%%%%%%%%%%%%
\begin{proposition}\label{propUC}
Let $0<s<1$, $p>2$, and assume
\textbf{(F1)}-\textbf{(F2)}. Let $u$ be a positive bounded continuous local weak solution of \eqref{eq1} satisfying \eqref{eq3}. Then $u$ is uniformly continuous in $\Rn$.
\end{proposition}
%%%%%%%%%%%%%%%%%%%%%%%%%%%%%%%%%%%%%%%%%%%%%%%%%%%%%%%%%%%%%%%%
\begin{proof}
Let $M:=\|u\|_{L^\infty(\R^n)}$ and, for $R>0$, set \(
S_R:=\{x\in\R^n:|x_1|\leq R\}.\) For any $z\in S_R$, we have
\[
|f(x_1)g(u(x))|
\leq
\max_{|t|\leq R+2}|f(t)|
\max_{0\leq t\leq M}|g(t)|
=:K_R
\quad\text{in }B_2(z).
\]
Since $f$ and $g$ are continuous, $K_R<+\infty$ and is independent of $z\in S_R$. Moreover, since \( u\in W_{\rm loc}^{s,p}(\R^n)
\cap\mathcal L_{sp}^{p-1}(\R^n),\) we have $u\in\widetilde W^{s,p}(B_2(z))$ in the sense of \cite[Definition~2.1]{IMS}. Thus, by the interior H\"older estimate \cite[Corollary~5.5]{IMS}, there exist $\gamma\in(0,1)$ and $C=C(n,s,p)>0$ such that
\[
[u]_{C^\gamma(B_1(z))}
\leq C\left(
K_R^{\frac{1}{p-1}}
+\|u\|_{L^\infty(B_2(z))}
+\operatorname{Tail}(u;z,2)
\right),
\]
where
\[
\operatorname{Tail}(u;z,2)
:=
\left(
2^{sp}\int_{\R^n\setminus B_2(z)}
\frac{|u(y)|^{p-1}}{|z-y|^{n+sp}}\,dy
\right)^{\frac{1}{p-1}}.
\]
By boundedness of $u$, we obtain
\[
\operatorname{Tail}(u;z,2)
\leq C M.
\]
Consequently,
\(
[u]_{C^\gamma(B_1(z))} \leq C_R,
\)
where $C_R>0$ is independent of $z\in S_R$.
In particular,
\begin{equation}\label{eqUC}
|u(x)-u(y)|\leq C_R|x-y|^\gamma
\end{equation}
whenever $x\in S_R$ and $|x-y|<1$. Let $\varepsilon>0$. By \eqref{eq3}, there exists
$R>1$ such that
\[
|u(x)-\alpha|<\frac{\varepsilon}{3}
\quad\text{if }x_1<-R, \quad \text{and}  \quad
|u(x)-\beta|<\frac{\varepsilon}{3}
\quad\text{if }x_1>R.
\]
Choose
\(
\delta:=\min\left\{
1,\left(\frac{\varepsilon}{2C_R}\right)^{1/\gamma}
\right\}.
\) Let $x,y\in\R^n$ satisfy $|x-y|<\delta$. If $x,y\in\{x_1<-R\}$, then
\[
|u(x)-u(y)|
\leq |u(x)-\alpha|+|u(y)-\alpha|
<\varepsilon.
\]
Similarly, if $x,y\in\{x_1>R\}$, then
\[
|u(x)-u(y)|
\leq |u(x)-\beta|+|u(y)-\beta|
<\varepsilon.
\]
Otherwise, since $|x-y|<1$ and $R>1$,
at least one of the points belongs to $S_R$.
Therefore, by \eqref{eqUC},
\[
|u(x)-u(y)|
\leq C_R|x-y|^\gamma
<\varepsilon.
\]
Hence, $u$ is uniformly continuous in $\R^n$.
\end{proof}
%%%%%%%%%%%%%%%%%%%%%%%%%%%%%%%%%%%%%%%%%%%%%%%%%%%%%%%%%%%%%%%%%%%%%%%%%%%%%%%%%%%
\begin{proposition}[Weak-to-viscosity]
Let $0<s<1$, $p>2$. Let $\Omega\subset\R^n$ be open and let $H\in C(\Omega)$. If $v\in
C(\R^n)\cap W_{\rm loc}^{s,p}(\Omega)\cap\mathcal L_{sp}^{p-1}(\R^n)$ is a local weak
subsolution (respectively, supersolution) of
\begin{equation}\label{eq7}
(-\Delta)^s_pv=H(x)\qquad\text{in }\Omega,
\end{equation}
then $v$ is a viscosity subsolution (respectively, supersolution) of \eqref{eq7}.
\end{proposition}
\begin{proof}
This is the standard weak-to-viscosity implication for the fractional $p$-Laplacian; see
\cite{KKL19, Ataei2025, BM21}.
\end{proof}
\noindent We next introduce the regularization procedure used near the reflected minimum points. By the weak-to-viscosity implication, \(u\) satisfies the equation in the viscosity sense. Since the fractional \(p\)-Laplacian is invariant under reflection, the reflected function \(u_\lambda(x)=u(x^\lambda)\) satisfies
\[
(-\Delta)^s_pu_\lambda=f(x_1^\lambda)g(u_\lambda). \] Since $0<s<1$ and $p>2$, we have
$p>\frac{2}{2-s}$, so the sup and inf convolution results of \cite[Lemmas~2.2-2.4]{BiswasRoySen}
apply. For $\varepsilon>0$, we define
\[
u^\varepsilon(x) := \sup_{y\in\mathbb{R}^n} \left\{ u(y)-\frac{|x-y|^2}{2\varepsilon} \right\},
\quad \text{and} \quad (u_\lambda)_\varepsilon(x) := \inf_{y\in\mathbb{R}^n} \left\{
u_\lambda(y)+\frac{|x-y|^2}{2\varepsilon} \right\}.
\]
These are the sup-convolution of $u$ and the inf-convolution of $u_\lambda$, respectively.
% ----------------------------------------
\begin{definition}
A function $v$ is said to be $C^{1,1}$ at a point $x_0\in\Rn$, denoted by $v\in
C^{1,1}(x_0)$, if there exist $\xi\in\Rn$ and constants $M,r>0$ such that
\[
|v(x_0+y)-v(x_0)-\xi\cdot y| \le M|y|^2, \qquad y\in B_r(0).
\]
In particular, $v$ is differentiable at $x_0$ and $\xi=\nabla v(x_0)$. For the sup-convolution defined above, we have
\[
u^\varepsilon(x)+\frac{|x|^2}{2\varepsilon} = \sup_{y\in\Rn} \left\{ u(y)+\frac{x\cdot
y}{\varepsilon} -\frac{|y|^2}{2\varepsilon} \right\}.
\]
The sup-convolution \(u^\varepsilon\) is semiconvex. Similarly,
\[
(u_\lambda)_\varepsilon(x)-\frac{|x|^2}{2\varepsilon} = \inf_{y\in\Rn} \left\{
u_\lambda(y)-\frac{x\cdot y}{\varepsilon} +\frac{|y|^2}{2\varepsilon} \right\},
\]
and hence $(u_\lambda)_\varepsilon$ is semiconcave. These properties will be used at the minimum
points of $(u_\lambda)_\varepsilon-u^\varepsilon$.
    \end{definition}
% ----------------------------------------
\begin{lemma}[Regularization at minimum points]
\label{lem1}
Let $0<s<1$, $p>2$, and let
\(
u\in C^1(\R^n)\cap L^\infty(\R^n) \cap\mathcal L_{sp}^{p-1}(\R^n)
\)
be a positive, uniformly continuous local weak solution of \eqref{eq1}, where $f\in C(\R)$ and
$g$ is locally Lipschitz. Fix $\lambda\in\R$ and let $D\subset\Sigma_\lambda$ be an open set
contained in a strip $\{x:a_0<x_1<b_0\}$ with $-\infty<a_0<b_0<\infty$. Then, for all sufficiently small $\varepsilon>0$,
\begin{align}
(-\Delta)^s_pu^\varepsilon
&\le
f(x_1)g(u^\varepsilon)+o_\varepsilon(1)
\label{eq8}\\
(-\Delta)^s_p(u_\lambda)_\varepsilon
&\ge
f(x_1^\lambda)g((u_\lambda)_\varepsilon)-o_\varepsilon(1)
\label{eq9}
\end{align}
in $D$ in the viscosity sense, where $o_\varepsilon(1)\to0$ uniformly in $D$ as
$\varepsilon\to0$. Moreover, if $x_\varepsilon\in D$ is a local minimum point of
\(
(u_\lambda)_\varepsilon-u^\varepsilon,
\)
then $u^\varepsilon$ and $(u_\lambda)_\varepsilon$ are pointwise $C^{1,1}$ at $x_\varepsilon$. Consequently, both \eqref{eq8}-\eqref{eq9} are classically well defined at $x_\varepsilon$.
\end{lemma}
% ----------------------------------------
\begin{proof}
Since $u$ is a continuous local weak solution, the weak-to-viscosity implication gives
\[
(-\Delta)^s_pu=f(x_1)g(u)
\]
in the viscosity sense. Recall that
\(
u_\lambda(x)=u(x^\lambda), ~~ x^\lambda=(2\lambda-x_1,x').
\)
Hence
\[
(-\Delta)^s_pu_\lambda=f(x_1^\lambda)g(u_\lambda)
\]
in the viscosity sense. We follow the argument in \cite[Lemma~2.2]{BiswasRoySen} on the entire strip. Put $M=\|u\|_\infty$. The optimizing points in the two convolutions have distance at most $2\sqrt{M\varepsilon}$ from $x$. Indeed, the choice $y=x$ in each extremum and boundedness give this bound. Thus the optimizing points for $x\in D$ belong to a fixed enlarged strip for $\varepsilon$ small. Write $H(x)=f(x_1)g(u(x))$ and $H_\lambda(x)=f(x_1^\lambda)g(u_\lambda(x))$. Both functions are uniformly continuous on that enlarged strip, by uniform continuity of $u$, the Lipschitz continuity of $g$ on $[0,M]$, and continuity of $f$ on bounded intervals. The translation invariance of the operator gives, in the viscosity sense,
\[
(-\Delta)^s_pu^\varepsilon(x)\le H(x)+d_\varepsilon, \qquad
(-\Delta)^s_p(u_\lambda)_\varepsilon(x)\ge H_\lambda(x)-d_\varepsilon,
\]
where $d_\varepsilon$ is bounded by the sum of the moduli of continuity of the two sources at
$2\sqrt{M\varepsilon}$. In particular, $d_\varepsilon\to0$ uniformly in $D$. More explicitly, a test function touching the sup-convolution from above can be translated and shifted by a constant to touch $u$ from above at an optimizing point. Outside the test ball the translated function $u$ minus the optimizing constant lies below the sup-convolution; monotonicity of $J_p$ then yields the subsolution inequality. The inf-convolution inequality follows similarly.

\noindent Moreover, the same bound on the optimizing displacement gives uniform convergence of both convolutions on $\Rn$ since $u$ is uniformly continuous. The boundedness of $f$ on the enlarged strip and local Lipschitz continuity of $g$ yield
\[
f(x_1)g(u^\varepsilon)=H(x)+o_\varepsilon(1),\qquad
f(x_1^\lambda)g((u_\lambda)_\varepsilon)=H_\lambda(x)+o_\varepsilon(1)
\]
uniformly in $D$, proving \eqref{eq8}-\eqref{eq9}. The preceding translation argument also applies to bounded uniformly continuous viscosity solutions with any prescribed sources
$H,H_\lambda$ uniformly continuous on the enlarged strip.
Finally, $u^\varepsilon$ is semiconvex and $(u_\lambda)_\varepsilon$ is semiconcave. If
$x_\varepsilon$ is a local minimum point of
\(
(u_\lambda)_\varepsilon-u^\varepsilon,
\)
then \cite[Lemma~2.3]{BiswasRoySen} gives \((u_\lambda)_\varepsilon, u^\varepsilon \in C^{1,1}\)
at $x_\varepsilon$. Since $0<s<1$ and $p>2$, we have
\(
p>\frac{2}{2-s}.
\)
Therefore, by \cite[Lemma~2.4]{BiswasRoySen}, the fractional $p$-Laplacians of $u^\varepsilon$
and $(u_\lambda)_\varepsilon$ are classically well defined at $x_\varepsilon$. The
viscosity inequalities hold at this point with the classical principal value operators.
%%%%%%%%%%%%%%%%%%%%%%%%%%%%%%%%%%%%%%%%%%%%%%%%%%%%%%%%%%%%%%%%%%%%%%%%%%%%%%%%%%%%%%%%%%%%%%%%%%%%%%%%%%%%%%%%%%%%%%%%%%%%%%%%%
\end{proof}
\begin{lemma}\label{lem2}
Let $0<s<1$ and $p>2$. Assume that $v\in\mathcal L_{sp}^{p-1}(\mathbb R^n)$ and that $v\in C^{1,1}(x_0)$ at some $x_0\in\mathbb R^n$. Let $\psi\in C_c^\infty(\mathbb R^n)$. Then, for every sufficiently small $\delta>0$ and every $0<\tau\le1$,
\begin{equation}
\label{eq10}
\left| (-\Delta)^s_p(v-\tau\psi)(x_0) - (-\Delta)^s_pv(x_0) \right| \le \tau C_\delta +
C\delta^{p(1-s)},
\end{equation}
where $C$ is independent of $\tau$ and $\delta$,
while $C_\delta$ is independent of $\tau$.
Both constants may depend on $n,s,p,v,x_0$ and $\psi$.
%%%%%%%%%%%%%%%%%%%%%%%%%%%%%%%%%%%%%%%%%%%%%%%%%%%%%%%%%%%%%%%%%%%%%%%%%%%%%%%%%%%%%%%%%%%%%%%%%%%%%%%%%%%%%%%%%%%%%%%%%%%%%
\end{lemma}
%%%%%%%%%%%%%%%%%%%%%%%%%%%%%%%%%%%%%%%%%%%%%%%%%%%%%%%%%%%%%%%%%%%%%%%%%%%%%%%%%%%%%%%%%%%%%%%%%%%%%%%%%%%%%%%%%%%%%%%%%
% ----------------------------------------
\begin{proof}
Set $v_\tau:=v-\tau\psi$. Since $v\in C^{1,1}(x_0)\cap\mathcal L_{sp}^{p-1}(\mathbb R^n)$, the fractional $p$-Laplacian of $v$ is classically defined at $x_0$. Since $\psi\in
C_c^\infty(\mathbb R^n)$, the same is true for $v_\tau$. By the definition of the fractional
$p$-Laplacian,
\begin{align}
&(-\Delta)^s_pv_\tau(x_0)-(-\Delta)^s_pv(x_0)
= C_{n,s,p}\,\mathrm{PV}\int_{\mathbb R^n} \frac{ J_p(v_\tau(x_0)-v_\tau(y)) - J_p(v(x_0)-v(y))
}
{|x_0-y|^{n+sp}}\,dy.
\label{eq35}
\end{align}
We divide the integral into the two regions $B_\delta(x_0)$ and $B_\delta^c(x_0)$.
%%%%%%%%%%%%%%%%%%%%%%%%%%%%%%%%%%%%%%%%%%%%%%%%%%%%%%%%%%%%%%%%%%%%%%%%%%%%%%%%%%%%%%%%%%%%%%%%%%%%%%%%%%%%%%%%%%%%%%%%%%%%%%%%%%%%%%%%%%
\medskip

\noindent\textit{\textbf{Case I:} $y\in B_\delta^c(x_0)$.} Set $A:=v(x_0)-v(y)$ and
$B:=\psi(x_0)-\psi(y)$. Then $v_\tau(x_0)-v_\tau(y)=A-\tau B$. Since $J_p(t)=|t|^{p-2}t$, the fundamental theorem of calculus gives
\begin{equation*}
J_p(A-\tau B)-J_p(A) = -\tau(p-1)B \int_0^1|A-t\tau B|^{p-2}\,dt.
\end{equation*}
Hence, using $0<\tau\le1$, we have
\begin{align*}
|J_p(A-\tau B)-J_p(A)|
&\le C\tau|B| \left( |A|^{p-2}+|B|^{p-2} \right).
\end{align*}
Since $\psi\in C_c^\infty(\mathbb R^n)$, $|B|\le2\|\psi\|_\infty$. Moreover,
\[
|A|^{p-2} = |v(x_0)-v(y)|^{p-2} \le C\bigl( |v(x_0)|^{p-2}+|v(y)|^{p-2} \bigr).
\]
Therefore,
\begin{equation*}
|J_p(A-\tau B)-J_p(A)| \le C\tau\bigl(1+|v(y)|^{p-2}\bigr),
\end{equation*}
where $C$ is independent of $\tau$ and $y$. It follows that
\begin{align*}
&\left|
\int_{B_\delta^c(x_0)} \frac{ J_p(v_\tau(x_0)-v_\tau(y)) - J_p(v(x_0)-v(y))
}
{|x_0-y|^{n+sp}}\,dy \right| \le C\tau \int_{B_\delta^c(x_0)} \frac{1+|v(y)|^{p-2}}
{|x_0-y|^{n+sp}}\,dy.
\end{align*}
The last integral is finite. On every bounded subset of $B_\delta^c(x_0)$, the denominator is
bounded away from zero. Since $v\in L_{\mathrm{loc}}^{p-1}(\mathbb R^n)$ and $p-2<p-1$, we have $|v|^{p-2}\in L_{\mathrm{loc}}^1(\mathbb R^n)$. For sufficiently large $|y|$, $|x_0-y|\ge
c(1+|y|)$ for some $c>0$. Moreover, since $p>2$, $|v(y)|^{p-2}\le1+|v(y)|^{p-1}$. Hence
\begin{align*}
\int_{B_\delta^c(x_0)} \frac{1+|v(y)|^{p-2}} {|x_0-y|^{n+sp}}\,dy
&\le
C_\delta + C\int_{\mathbb R^n} \frac{1+|v(y)|^{p-1}} {1+|y|^{n+sp}}\,dy <\infty,
\end{align*}
where the last inequality follows from $v\in\mathcal L_{sp}^{p-1}(\mathbb R^n)$. Consequently,
\begin{equation}
\label{eq36}
\left| \int_{B_\delta^c(x_0)} \frac{ J_p(v_\tau(x_0)-v_\tau(y)) - J_p(v(x_0)-v(y))
}
{|x_0-y|^{n+sp}}\,dy \right| \le \tau C_\delta.
\end{equation}
%%%%%%%%%%%%%%%%%%%%%%%%%%%%%%%%%%%%%%%%%%%%%%%%%%%%%%%%%%%%%%%%%%%%%%%%%%%%%%%%%%%%%
\medskip
\noindent
\textit{\textbf{Case II:} $y\in B_\delta(x_0)$.} Since $v\in C^{1,1}(x_0)$, there exist $\xi\in\mathbb R^n$, $M>0$, and $r_0>0$ such that
\begin{equation*}
|v(x_0+z)-v(x_0)-\xi\cdot z| \le M|z|^2, \qquad |z|<r_0.
\end{equation*}
Thus
\begin{equation}
\label{eq37}
v(x_0)-v(x_0+z) = -\xi\cdot z+R(z), \qquad |R(z)|\le M|z|^2.
\end{equation}
Since $J_p$ is odd and $B_\delta(0)$ is symmetric,
\begin{equation*}
\mathrm{PV}\int_{B_\delta(0)} \frac{J_p(-\xi\cdot z)} {|z|^{n+sp}}\,dz =0.
\end{equation*}
We also use the following inequality
\begin{equation}
\label{eq38}
|J_p(a)-J_p(b)| \le C_p(|a|+|b|)^{p-2}|a-b|.
\end{equation}
Using \eqref{eq37}-\eqref{eq38}, we obtain
\begin{align*}
&\left|
\mathrm{PV}\int_{B_\delta(x_0)} \frac{J_p(v(x_0)-v(y))} {|x_0-y|^{n+sp}}\,dy \right|
\\
&=
\left| \mathrm{PV}\int_{B_\delta(0)} \frac{ J_p(-\xi\cdot z+R(z))-J_p(-\xi\cdot z)
}
{|z|^{n+sp}}\,dz \right| \le C\int_{B_\delta(0)} \frac{ \bigl(|\xi||z|+M|z|^2\bigr)^{p-2} M|z|^2
}
{|z|^{n+sp}}\,dz.
\end{align*}
For $\delta<\min\{1,r_0\}$,
\[
\bigl(|\xi||z|+M|z|^2\bigr)^{p-2}M|z|^2 \le C|z|^p.
\]
Therefore,
\begin{align}
\left| \mathrm{PV}\int_{B_\delta(x_0)} \frac{J_p(v(x_0)-v(y))} {|x_0-y|^{n+sp}}\,dy \right| \le
C\int_{B_\delta(0)} |z|^{p-n-sp}\,dz \le C_{x_0}\delta^{p(1-s)}.
\label{eq39}
\end{align}
We estimate the corresponding integral for $v_\tau$. Since $\psi$ is smooth, Taylor's theorem yields
\[
\psi(x_0+z)-\psi(x_0) = \nabla\psi(x_0)\cdot z+R_\psi(z), \qquad |R_\psi(z)| \le C_\psi|z|^2.
\]
Hence
\begin{equation}
\label{eq40}
v_\tau(x_0)-v_\tau(x_0+z) = -\xi_\tau\cdot z+R_\tau(z),
\end{equation}
where $\xi_\tau:=\xi-\tau\nabla\psi(x_0)$ and $|R_\tau(z)|\le(M+C_\psi)|z|^2$. Since
$0<\tau\le1$,
\[
|\xi_\tau| \le |\xi|+\|\nabla\psi\|_\infty,
\]
so the linear coefficient and the quadratic remainder in \eqref{eq40} are bounded independently of $\tau$. Repeating the preceding argument for $v_\tau$, we obtain
\begin{equation}
\label{eq41}
\left| \mathrm{PV}\int_{B_\delta(x_0)} \frac{J_p(v_\tau(x_0)-v_\tau(y))} {|x_0-y|^{n+sp}}\,dy
\right| \le C_{x_0}\delta^{p(1-s)},
\end{equation}
where $C_{x_0}$ is independent of $\tau$. Combining \eqref{eq39} and \eqref{eq41}, we get
\begin{align}
&\left|
\mathrm{PV}\int_{B_\delta(x_0)} \frac{ J_p(v_\tau(x_0)-v_\tau(y)) - J_p(v(x_0)-v(y))
}
{|x_0-y|^{n+sp}}\,dy \right| \le C_{x_0}\delta^{p(1-s)}.
\label{eq42}
\end{align}
Finally, combining \eqref{eq36} and \eqref{eq42} in \eqref{eq35}, and absorbing the normalization constant $C_{n,s,p}$ into the constants, we obtain
\[
\left| (-\Delta)^s_p(v-\tau\psi)(x_0) - (-\Delta)^s_pv(x_0) \right| \le \tau C_\delta +
C_{x_0}\delta^{p(1-s)}.
\]
This proves \eqref{eq10} with $C=C_{x_0}$.
\end{proof}
%%%%%%%%%%%%%%%%%%%%%%%%%%%%%%%%%%%%%%%%%%%%%%%%%%%%%%%%%%%%%%%%%%%%%%%%%%%%%%%%%%%%%%%%%
We recall the following lemma from \cite{ChenWu2019}.
\begin{lemma}
\label{lem3}
Let $p\geq2$. Then there exists a constant $C_p>0$, depending only on $p$, such that
\[
J_p(t_2)-J_p(t_1)\geq C_p(t_2-t_1)^{p-1}
\]
for every $t_2\geq t_1$.
\end{lemma}
% ----------------------------------------
%%%%%%%%%%%%%%%%%%%%%%%%%%%%%%%%%%%%%%%%%%%%%%%%%%%%%%%%%%%%%%%%%%%%%%%%%%%%%%%%%%%%%%%%%%%%%%%%%%%%%%%%%%%%%%%%%%%
\section{Reflected inequality and comparison principle}
\label{sec2}
\noindent In this section, we derive the reflected inequality and establish a reflected comparison principle using the regularization
and perturbation estimates obtained in the previous section.
%%%%%%%%%%%%%%%%%%%%%%%%%%%%%%%%%%%%%%%%%%%%%%%%%%%%%%%%%%%%%%%%%%%%%%%%%%%%%%%%%%%%%%%%

\noindent Recall the notation \eqref{eq5}-\eqref{eq6}.
We define
\begin{equation*}
M_\lambda(x):=
\begin{cases}
\dfrac{g(u_\lambda(x))-g(u(x))} {u_\lambda(x)-u(x)},
& u_\lambda(x)\ne u(x),\\[2mm]
0,
& u_\lambda(x)=u(x).
\end{cases}
\end{equation*}
Since $u$ is positive and bounded, and $g$ is nondecreasing and locally Lipschitz in \([0,
+\infty)\), there exists $L_g:=\operatorname{Lip} (g;[0,\|u\|_{L^\infty(\mathbb R^n)}])$ such that
\begin{equation*}
0\le M_\lambda(x)\le L_g \qquad\text{for all }x\in\mathbb R^n.
\end{equation*}
%%%%%%%%%%%%%%%%%%%%%%%%%%%%%%%%%%%%%%%%%%%%%%%%%%%%%%%%%%%
By reflection invariance, we define
\[
H(x):=f(x_1)g(u(x)),\qquad H_\lambda(x):=f(x_1^\lambda)g(u_\lambda(x)).
\]
The equations are understood in the weak and viscosity senses; their right-hand sides satisfy
the following pointwise algebraic identity:
%%%%%%%%%%%%%%%%%%%%%%%%%%%%%%%%%%%%%%%%%%%%%%%%%%%%%%%%%%
\begin{align*}
H_\lambda(x)-H(x)
&=
f(x_1^\lambda)g(u_\lambda(x)) - f(x_1)g(u(x))
\\
&=
\bigl[f(x_1^\lambda)-f(x_1)\bigr]g(u_\lambda(x)) + f(x_1)\bigl[g(u_\lambda(x))-g(u(x))\bigr]
\\
&=
\bigl[f(x_1^\lambda)-f(x_1)\bigr]g(u_\lambda(x)) + f(x_1)M_\lambda(x)w_\lambda(x).
\end{align*}
Since $x_1^\lambda>x_1$ for $x\in\Sigma_\lambda$, $f$ is strictly increasing, and $g\ge0$, it follows that
\begin{equation}
\label{eq11}
H_\lambda-H+c_\lambda(x)w_\lambda\ge0\quad\text{in }\Sigma_\lambda,
\qquad c_\lambda(x):=-f(x_1)M_\lambda(x).
\end{equation}
%%%%%%%%%%%%%%%%%%%%%%%%%%%%%%%%%%%%%%%%%%%%%%%%%%%%%%%%%%%%%
The sources $H,H_\lambda$ are uniformly continuous on every fixed enlarged strip. The
coefficient $c_\lambda$ is bounded on every such strip. When $f\le0$, we have $c_\lambda\ge0$,
and \eqref{eq11} implies $H-H_\lambda\le0$ at every point of $\Sigma_\lambda$ where $w_\lambda<0$. This is the sign used in the next lemma.
%%%%%%%%%%%%%%%%%%%%%%%%%%%%%%%%%%%%%%%%%%%%%%%%%%%%%%%%%%%%%%%%%%%%%%%%%%%%%%%%%%%%%%%%%%%%%%%%%%%
\begin{lemma}\label{lem4}
Assume that $\Omega$ is an open set in $\Sigma_\lambda$, possibly unbounded, contained in $\{x:\lambda-\ell<x_1<\lambda\}$ for some finite $\ell>0$. Suppose that $u$ is bounded and uniformly continuous and satisfies $(-\Delta)^s_pu=H$, $(-\Delta)^s_pu_\lambda=H_\lambda$ in the viscosity sense on $\Rn$, with $H,H_\lambda$ uniformly continuous on enlarged strips. Let $0<s<1$, $p>2$. If
\[
\begin{cases}
H_\lambda-H+c_\lambda(x)w_\lambda\ge0 &\text{in }\Omega,\\
w_\lambda\ge0 &\text{in }\Sigma_\lambda\setminus\Omega,\\
c_\lambda(x)\ge0 &\text{where }w_\lambda(x)<0\text{ in }\Omega,
\end{cases}
\]
then $w_\lambda(x)\ge0$ in $\Omega$.
\end{lemma}
%%%%%%%%%%%%%%%%%%%%%%%%%%%%%%%%%%%%%%%%%%%%%%%%%%%%%%%%%%%%%%%%%%%%%%%%%%%%%%%%%%%%%%%%%%%%%%%%%%%%%%%%%%%%%%%%%%%
\begin{proof}
Suppose, to the contrary, that $a=\inf_\Omega w_\lambda<0$. Since $w_\lambda\ge0$ in
$\Sigma_\lambda\setminus\Omega$, this is also its infimum on $\Sigma_\lambda$. We first regularize $u$ and $u_\lambda$. For $\sigma>0$,
let
\begin{equation*}
U_\sigma(x):= u^\sigma(x) = \sup_{y\in\mathbb R^n} \left\{ u(y)-\frac{|x-y|^2}{2\sigma}
\right\}, \qquad V_\sigma(x):= (u_\lambda)_\sigma(x) = \inf_{y\in\mathbb R^n} \left\{
u_\lambda(y)+\frac{|x-y|^2}{2\sigma} \right\}.
\end{equation*}
Since $u$ is bounded and uniformly continuous,
\begin{equation}
\label{eq12}
U_\sigma\to u, \qquad V_\sigma\to u_\lambda \quad\text{uniformly in }\mathbb R^n \quad\text{as
}\sigma\to0.
\end{equation}
Set
\begin{equation*}
\theta_\sigma:= \|U_\sigma-u\|_{L^\infty(\mathbb R^n)} +
\|V_\sigma-u_\lambda\|_{L^\infty(\mathbb R^n)}.
\end{equation*}
Then $\theta_\sigma\to0$ as $\sigma\to0$. Define $q_\sigma:=V_\sigma-U_\sigma$ and
$a_\sigma:=\inf_\Omega q_\sigma$. From \eqref{eq12},
\begin{equation}
\label{eq13}
\|q_\sigma-w_\lambda\|_{L^\infty(\mathbb R^n)} \le\theta_\sigma, \qquad
|a_\sigma-a|\le\theta_\sigma.
\end{equation}
By the regularization argument in the proof of
Lemma~\ref{lem1}, we have the two viscosity inequalities
\begin{align*}
(-\Delta)^s_pU_\sigma(x)&\le H(x)+d_\sigma,\\
(-\Delta)^s_pV_\sigma(x)&\ge H_\lambda(x)-d_\sigma,
\end{align*}
where $d_\sigma\to0$ uniformly on the strip. At points where both $U_\sigma$ and $V_\sigma$
are pointwise $C^{1,1}$, the viscosity inequalities
hold in the classical sense and give 
\begin{equation}\label{eq14}
(-\Delta)^s_pU_\sigma(x)-(-\Delta)^s_pV_\sigma(x) \le H(x)-H_\lambda(x)+2d_\sigma.
\end{equation}
Since $w_\lambda$ is uniformly continuous and $w_\lambda=0$ on $T_\lambda$, and since $-a/2>0$, there exists $d_0=d_0(a)>0$ such that
\begin{equation}
\label{eq15}
\operatorname{dist}(x,T_\lambda)<d_0 \quad\Longrightarrow\quad |w_\lambda(x)|<\frac{-a}{2}.
\end{equation}
Put $r:=d_0/4$. Choose $\sigma>0$ sufficiently small so that
\begin{equation}
\label{eq16}
\theta_\sigma<\frac{-a}{16}.
\end{equation}
Then, by \eqref{eq13},
\begin{equation}
\label{eq17}
a_\sigma \le a+\theta_\sigma < \frac{15a}{16} <0.
\end{equation}
Since $\Omega$ may be unbounded, the infimum $a_\sigma$ need not be attained. Choose a
minimizing sequence $\{x^k\}\subset\Omega$ such that $q_\sigma(x^k)\to a_\sigma$. For all
sufficiently large $k$, we may assume that
\begin{equation}
\label{eq18}
q_\sigma(x^k) < a_\sigma+\frac{-a}{16}.
\end{equation}
Using \eqref{eq13}, \eqref{eq16}, \eqref{eq17} and \eqref{eq18}, we obtain
\begin{align*}
w_\lambda(x^k)
&\le
q_\sigma(x^k)+\theta_\sigma < \frac{13a}{16}<\frac{a}{2}.
\end{align*}
Hence, by \eqref{eq15},
\begin{equation}
\label{eq19}
d_k:= \operatorname{dist}(x^k,T_\lambda) = \lambda-x_1^k \ge d_0.
\end{equation}
Since $x^k\in\Omega$, we also have $d_k<\ell$. Let
\begin{equation*}
\eta(z):=
\begin{cases}
e\exp\left(\dfrac{1}{|z|^2-1}\right),
& |z|<1,\\[2mm]
0,
& |z|\ge1.
\end{cases}
\end{equation*}
Then $\eta\in C_c^\infty(\Rn)$, $\operatorname{supp}\eta=\overline{B_1(0)}$, $0\le\eta\le1$, and
$\eta(0)=1$. Put $\eta_r(z):=\eta(z/r)$, where $r=d_0/4$. Then
$\operatorname{supp}\eta_r=\overline{B_r(0)}$. Define
\begin{equation*}
\psi_{\lambda,k}(x):=\eta_r(x-x^k), \qquad \psi_k(x):=\eta_r\bigl(x-(x^k)^\lambda\bigr).
\end{equation*}
Since $\eta_r$ is radial and reflection across $T_\lambda$ is an isometry,
\[
\psi_{\lambda,k}(x^\lambda)=\psi_k(x), \qquad \psi_k(x^\lambda)=\psi_{\lambda,k}(x).
\]
Hence $\Phi_k:=\psi_{\lambda,k}-\psi_k$ is antisymmetric with respect to $T_\lambda$. Since
$r=d_0/4$ and $d_k\ge d_0$, the support of $\psi_{\lambda,k}$ is contained in $\Sigma_\lambda$, whereas the support of $\psi_k$ is contained in the reflected half-space. Therefore, for
$x\in\Sigma_\lambda$, we have
\begin{equation*}
\psi_k(x)=0, \qquad \Phi_k(x)=\psi_{\lambda,k}(x), \qquad \Phi_k(x^k)=1.
\end{equation*}
Since $q_\sigma(x^k)-a_\sigma\to0$,  we may choose $\varepsilon_k>0$ such that
$\varepsilon_k\to0$,
\begin{equation*}
q_\sigma(x^k)-\varepsilon_k<a_\sigma,
\end{equation*}
and $0<\varepsilon_k<\min\{1,(-\theta_\sigma-a_\sigma)/2\}$. The right-hand side is positive,
since \eqref{eq16} and \eqref{eq17} imply $\theta_\sigma+a_\sigma<0$. Now, set
\begin{equation*}
Q_k(x):= q_\sigma(x)-\varepsilon_k\Phi_k(x).
\end{equation*}
For $x\in\Sigma_\lambda\setminus B_r(x^k)$, we have $\Phi_k(x)=0$. If $x\in\Omega$, then
$q_\sigma(x)\ge a_\sigma$ by the definition of $a_\sigma$. If $x\in\Sigma_\lambda\setminus\Omega$, then $w_\lambda(x)\ge0$ and
$\|q_\sigma -w_\lambda\|_\infty\le\theta_\sigma$, so that $q_\sigma(x)\ge-\theta_\sigma>a_\sigma$. Consequently,
\begin{equation*}
Q_k(x)\ge a_\sigma \qquad \text{for all }x\in \Sigma_\lambda\setminus B_r(x^k).
\end{equation*}
On the other hand, since $\Phi_k(x^k)=1$,
\begin{equation*}
Q_k(x^k) = q_\sigma(x^k)-\varepsilon_k < a_\sigma.
\end{equation*}
Moreover, for $x\in\Sigma_\lambda\setminus\Omega$,
\[
Q_k(x) \ge -\theta_\sigma-\varepsilon_k > a_\sigma.
\]
Hence, since $\overline{B_r(x^k)}\subset\Sigma_\lambda$ is compact and $Q_k$ is continuous, the minimum of $Q_k$ over $\Sigma_\lambda$ is attained at an interior point $\bar x^k\in
B_r(x^k)\cap\Omega$, and
\begin{equation}
\label{eq20}
m_k:= Q_k(\bar x^k) = \min_{\Sigma_\lambda}Q_k < a_\sigma < \frac{15a}{16} <0.
\end{equation}
%%%%%%%%%%%%%%%%%%%%%%%%%%%%%%%%%%%%%%%%%%%%%%%%%%%%%%%%%%%%%%%%%%%%%%%%%%%%%%%%%%%%%%%%%%%%%%

\noindent The geometry of the bump perturbation and the reflected supports
is illustrated in Figure~\ref{fig2}.

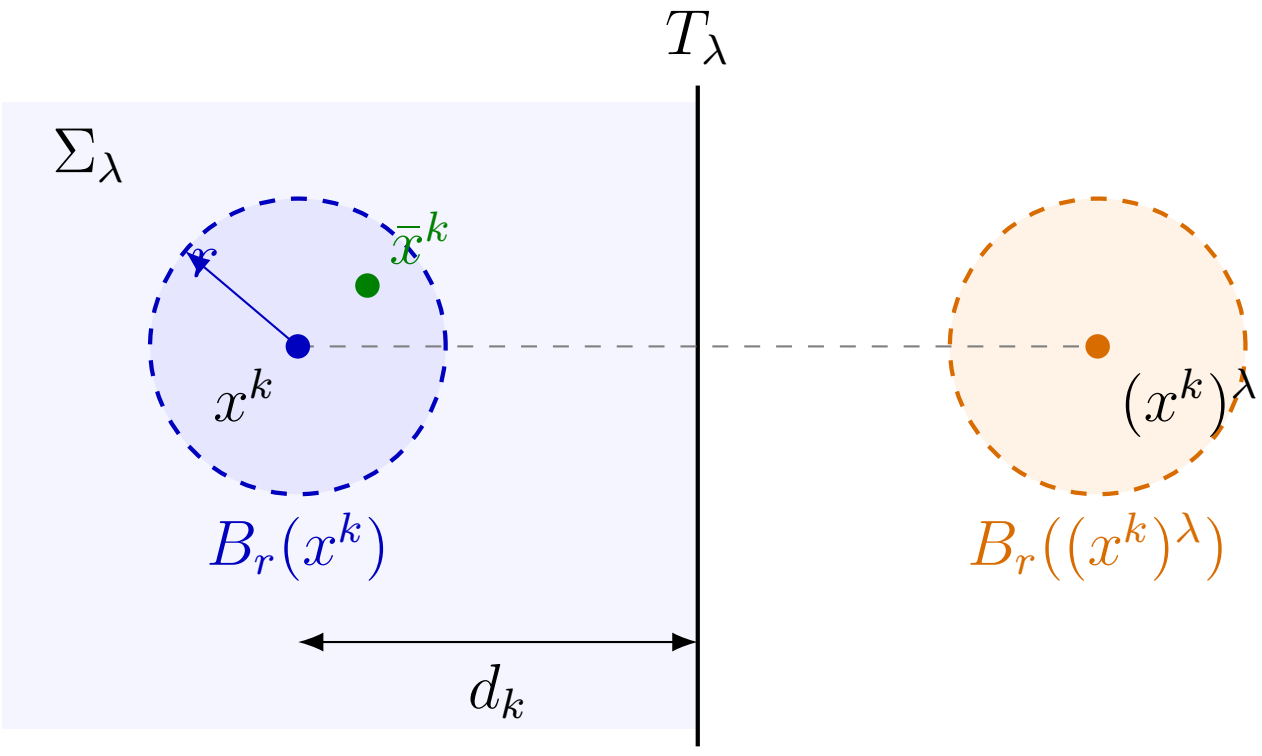
\begin{figure}[htbp]
\centering
\begin{tikzpicture}[scale=1.15,>=Latex]

% Left half-space
\fill[blue!4] (-4,-1.6) rectangle (0,2);

% Reflecting plane
\draw[thick] (0,-1.7) -- (0,2.1);
\node[above] at (0,2.1) {$T_\lambda$};

% Half-space label
\node at (-3.5,1.7) {$\Sigma_\lambda$};

% Left bump support
\fill[blue!10] (-2.3,0.6) circle (0.85);
\draw[blue!75!black,thick,dashed]
(-2.3,0.6) circle (0.85);

% Reflected bump support
\fill[orange!10] (2.3,0.6) circle (0.85);
\draw[orange!85!black,thick,dashed]
(2.3,0.6) circle (0.85);

% Reflection segment
\draw[dashed,gray] (-2.3,0.6) -- (2.3,0.6);

% Minimizing sequence point
\fill[blue!75!black] (-2.3,0.6) circle (2pt);
\node[below left] at (-2.3,0.6) {$x^k$};

% Reflected point
\fill[orange!85!black] (2.3,0.6) circle (2pt);
\node[below right] at (2.3,0.6) {$(x^k)^\lambda$};

% Perturbed minimum point
\fill[green!50!black] (-1.9,0.95) circle (2pt);
\node[above right,green!50!black]
at (-1.9,0.95) {$\bar{x}^k$};

% Radius of the bump
\draw[->,blue!75!black]
(-2.3,0.6) -- (-2.95,1.15)
node[midway,above left] {$r$};

% Labels of the balls
\node[blue!75!black] at (-2.3,-0.55)
{$B_r(x^k)$};

\node[orange!85!black] at (2.3,-0.55)
{$B_r((x^k)^\lambda)$};

% Distance from x^k to the reflecting plane
\draw[<->] (-2.3,-1.1) -- (0,-1.1);
\node[below] at (-1.15,-1.1) {$d_k$};

\end{tikzpicture}
\caption{Geometry of the bump perturbation and the reflected supports.}
\label{fig2}
\end{figure}

%%%%%%%%%%%%%%%%%%%%%%%%%%%%%%%%%%%%%%%%%%%%%%%%%%%%%%%%%%%%%%%%%%%%%%%
\noindent Define
\begin{equation*}
A_k:= U_\sigma-\varepsilon_k\psi_k, \qquad ~~~\text{and}~~~ B_k:= V_\sigma-\varepsilon_k\psi_{\lambda,k}.
\end{equation*}
Then $B_k-A_k=Q_k$, so $\bar x^k$ is a minimum point of $B_k-A_k$. Since $U_\sigma$ is
semiconvex and $V_\sigma$ is semiconcave, while the perturbations are smooth, $A_k$ is
semiconvex and $B_k$ is semiconcave. Therefore, by the semiconvexity-semiconcavity
\cite[Lemma~2.3]{BiswasRoySen}, we have
\begin{equation}
\label{eq21}
A_k,\ B_k,\ U_\sigma,\ V_\sigma \in C^{1,1}(\bar x^k).
\end{equation}
% ----------------------------------------
For fixed $\sigma$ and $a$, the constants in \eqref{eq21} are independent of $k$. Indeed,
$B_{d_0/2}(\bar x^k)\subset\Sigma_\lambda$, and the semiconvexity and semiconcavity constants of
$A_k$ and $B_k$ are uniform in $k$. Since $B_k-A_k$ attains its minimum at $\bar x^k$, we have
\[
A_k(\bar x^k+z)-A_k(\bar x^k) \leq B_k(\bar x^k+z)-B_k(\bar x^k).
\]
Combining this inequality with the semiconvexity of $A_k$ and the semiconcavity of $B_k$, there is a common gradient $\xi_k$ and a constant $K=\sigma^{-1}+\|D^2\eta_r\|_\infty$, independent of $k$, such that for $|z|<d_0/2$,
\begin{align*}
\xi_k\cdot z-K|z|^2
&\leq A_k(\bar x^k+z)-A_k(\bar x^k)\\
&\leq B_k(\bar x^k+z)-B_k(\bar x^k)\\
&\leq\xi_k\cdot z+K|z|^2.
\end{align*}
These inequalities give two-sided quadratic estimates for both functions. If $\xi_k\ne0$, take $z=(d_0/4)\xi_k/|\xi_k|$. We obtain
\[
|\xi_k|\leq\frac{8\|A_k\|_\infty}{d_0}+K\frac{d_0}{4}.
\]
Thus their common gradient is uniformly bounded in $k$. Since the bump functions have uniformly bounded derivatives, $U_\sigma$ and $V_\sigma$ also have uniform pointwise $C^{1,1}$ bounds at $\bar x^k$. Consequently, the corresponding fractional $p$-Laplacians are
well defined at $\bar x^k$. We now estimate from below and from above the quantity
\begin{equation*}
D_k:= (-\Delta)^s_pA_k(\bar x^k) - (-\Delta)^s_pB_k(\bar x^k).
\end{equation*}
Since $\bar x^k\in B_r(x^k)$ and $r=d_0/4$, it follows from \eqref{eq19} that
\begin{equation*}
\operatorname{dist}(\bar x^k,T_\lambda) \ge d_k-r \ge\frac{3d_0}{4}.
\end{equation*}
Moreover, since $d_k<\ell$ and $d_0\le d_k$,
\begin{equation*}
\delta_k:= \operatorname{dist}(\bar x^k,T_\lambda) \le d_k+r \le\frac54\ell.
\end{equation*}
On the one hand, by the definition of the fractional $p$-Laplacian,
\begin{align*}
D_k
&=
C_{n,s,p}\PV\int_{\mathbb R^n} \frac{ J_p(A_k(\bar x^k)-A_k(y)) - J_p(B_k(\bar x^k)-B_k(y))
}
{|\bar x^k-y|^{n+sp}}\,dy
\notag\\
&=
C_{n,s,p}\PV\int_{\Sigma_\lambda} \frac{ J_p(A_k(\bar x^k)-A_k(y)) - J_p(B_k(\bar x^k)-B_k(y))
}
{|\bar x^k-y|^{n+sp}}\,dy
\notag\\
&\quad+
C_{n,s,p}\int_{\Sigma_\lambda^c} \frac{ J_p(A_k(\bar x^k)-A_k(y)) - J_p(B_k(\bar x^k)-B_k(y))
}
{|\bar x^k-y|^{n+sp}}\,dy.
\end{align*}
Making the change of variables $y\mapsto y^\lambda$ in the second integral, we obtain
\begin{align*}
D_k
&=
C_{n,s,p}\PV\int_{\Sigma_\lambda} \frac{ J_p(A_k(\bar x^k)-A_k(y)) - J_p(B_k(\bar x^k)-B_k(y))
}
{|\bar x^k-y|^{n+sp}}\,dy
\notag\\
&\quad+
C_{n,s,p}\int_{\Sigma_\lambda} \frac{ J_p(A_k(\bar x^k)-A_k(y^\lambda)) - J_p(B_k(\bar
x^k)-B_k(y^\lambda))
}
{|\bar x^k-y^\lambda|^{n+sp}}\,dy.
\end{align*}
At fixed \(\sigma>0\), the regularized functions \(U_\sigma\) and \(V_\sigma\) are not exact reflections of each other. However, using
\(
u(y^\lambda)=u_\lambda(y),~~ u_\lambda(y^\lambda)=u(y),
\)
together with the definition of \(\theta_\sigma\), we obtain
\[
|U_\sigma(y^\lambda)-V_\sigma(y)| + |V_\sigma(y^\lambda)-U_\sigma(y)| \le2\theta_\sigma.
\]
Since $\psi_k(y^\lambda)=\psi_{\lambda,k}(y)$ and $\psi_{\lambda,k}(y^\lambda)=\psi_k(y)$, we have $A_k(y^\lambda)-B_k(y)=U_\sigma(y^\lambda)-V_\sigma(y)$ and $B_k(y^\lambda)-A_k(y)=V_\sigma(y^\lambda)-U_\sigma(y)$, and hence
\begin{equation}
\label{eq22}
|A_k(y^\lambda)-B_k(y)| + |B_k(y^\lambda)-A_k(y)| \le2\theta_\sigma.
\end{equation}
To handle the error caused by the regularization, define
\begin{align*}
E_{\sigma,k}(y)
&:=
J_p(A_k(\bar x^k)-A_k(y^\lambda)) -
J_p(A_k(\bar x^k)-B_k(y))\\
&\quad+J_p(B_k(\bar x^k)-A_k(y))
- J_p(B_k(\bar x^k)-B_k(y^\lambda)).
\end{align*}
Then
\begin{align*}
&J_p(A_k(\bar x^k)-A_k(y^\lambda))
-
J_p(B_k(\bar x^k)-B_k(y^\lambda))\\
&=J_p(A_k(\bar x^k)-B_k(y))
- J_p(B_k(\bar x^k)-A_k(y)) + E_{\sigma,k}(y).
\end{align*}
By adding and subtracting suitable reflected terms, we decompose the integral as
\begin{equation}
\label{eq23}
\frac{D_k}{C_{n,s,p}} = I_{1,k}+I_{2,k}+R_{\sigma,k},
\end{equation}
where
\begin{align*}
I_{1,k}
&:=
\int_{\Sigma_\lambda} \frac{1}{|\bar x^k-y^\lambda|^{n+sp}} \Big[ J_p(A_k(\bar x^k)-A_k(y)) -
J_p(B_k(\bar x^k)-A_k(y))
\notag\\
&\hspace{15mm}
+ J_p(A_k(\bar x^k)-B_k(y)) - J_p(B_k(\bar x^k)-B_k(y)) \Big]\,dy,
\end{align*}
and
\begin{align*}
I_{2,k}
&:=
\PV\int_{\Sigma_\lambda} \left( \frac{1}{|\bar x^k-y|^{n+sp}} - \frac{1}{|\bar
x^k-y^\lambda|^{n+sp}}
\right)\\
&\quad\times\Big[
J_p(A_k(\bar x^k)-A_k(y)) - J_p(B_k(\bar x^k)-B_k(y)) \Big]\,dy.
\end{align*}
The following additional term
\begin{equation*}
R_{\sigma,k} := \int_{\Sigma_\lambda} \frac{E_{\sigma,k}(y)} {|\bar x^k-y^\lambda|^{n+sp}}\,dy
\end{equation*}
represents the error caused by the loss of exact reflection after regularization. Since all the arguments of $J_p$ remain in a fixed bounded interval and $J_p(t)=|t|^{p-2}t$ is Lipschitz on
bounded intervals for $p>2$, \eqref{eq22} implies
\begin{equation}
\label{eq24}
|R_{\sigma,k}| \le C\theta_\sigma \int_{\Sigma_\lambda} \frac{dy}{|\bar x^k-y^\lambda|^{n+sp}},
\end{equation}
where $C>0$ is independent of both $k$ and $\sigma$, because the functions and bumps are
uniformly bounded.

\noindent We first estimate $I_{1,k}$. Since
$Q_k=B_k-A_k$ and $Q_k(\bar x^k)=m_k$, from \eqref{eq20} we have
\begin{equation*}
B_k(\bar x^k)-A_k(\bar x^k) = m_k<0, \qquad A_k(\bar x^k)-B_k(\bar x^k) = -m_k \ge\frac{-a}{2}.
\end{equation*}
By Lemma~\ref{lem3}, for every $y\in\Sigma_\lambda$,
\begin{align*}
&J_p(A_k(\bar x^k)-A_k(y))
- J_p(B_k(\bar x^k)-A_k(y))
\notag\\
&\quad+
J_p(A_k(\bar x^k)-B_k(y)) - J_p(B_k(\bar x^k)-B_k(y))
\notag\\
&\ge
2 C_p(-m_k)^{p-1} \ge C_p\left(\frac{-a}{2}\right)^{p-1}.
\end{align*}
Therefore,
\begin{equation}
\label{eq25}
I_{1,k} \ge C_p\left(\frac{-a}{2}\right)^{p-1} \int_{\Sigma_\lambda} \frac{dy}{|\bar
x^k-y^\lambda|^{n+sp}}.
\end{equation}
Next we estimate $I_{2,k}$. Since $\bar x^k$ is a minimum point of $Q_k=B_k-A_k$ in
$\Sigma_\lambda$,
\begin{equation*}
Q_k(y)-Q_k(\bar x^k)\ge0 \qquad\text{for all }y\in\Sigma_\lambda.
\end{equation*}
Hence
\begin{align*}
&[A_k(\bar x^k)-A_k(y)]
- [B_k(\bar x^k)-B_k(y)] = Q_k(y)-Q_k(\bar x^k) \ge0.
\end{align*}
Since $J_p$ is strictly increasing,
\begin{equation*}
J_p(A_k(\bar x^k)-A_k(y)) - J_p(B_k(\bar x^k)-B_k(y)) \ge0.
\end{equation*}
Moreover, for $\bar x^k,y\in\Sigma_\lambda$, $y\ne\bar x^k$, $|\bar x^k-y|<|\bar x^k-y^\lambda|$, so that
\begin{equation*}
\frac{1}{|\bar x^k-y|^{n+sp}} - \frac{1}{|\bar x^k-y^\lambda|^{n+sp}} >0.
\end{equation*}
Consequently,
\begin{equation}
\label{eq26}
I_{2,k}\ge0.
\end{equation}
By translation and scaling,
\begin{equation}
\label{eq27}
\int_{\Sigma_\lambda} \frac{dy}{|\bar x^k-y^\lambda|^{n+sp}} = \kappa_{n,s,p}\delta_k^{-sp},
\end{equation}
where $\delta_k=\operatorname{dist}(\bar x^k,T_\lambda)$. We may require, when choosing $\sigma$ before constructing the minimizing sequence and bumps, that
\begin{equation}\label{eq28}
C\theta_\sigma\le\frac{C_p}{2}\left(\frac{-a}{2}\right)^{p-1}.
\end{equation}
This is possible since the constant in \eqref{eq24} is independent of $\sigma$. With this choice, \eqref{eq23}, \eqref{eq24}, \eqref{eq25}, \eqref{eq26}, and \eqref{eq27} give
\begin{equation}\label{eq29}
D_k\ge C_1(-a)^{p-1}\delta_k^{-sp}\ge C_1(-a)^{p-1}\ell^{-sp}=:L_a>0,
\end{equation}
where we used $\bar x^k\in\Omega$, hence $\delta_k<\ell$.

\noindent To derive a contradiction, we next estimate the same quantity from above. By \eqref{eq21}, the hypotheses of Lemma~\ref{lem2} are satisfied at $\bar x^k$. Hence, for every sufficiently small $\delta>0$,
\begin{align}
\left|(-\Delta)^s_pA_k(\bar x^k)-(-\Delta)^s_pU_\sigma(\bar x^k)\right|
&\le\varepsilon_k C_\delta+C_\sigma\delta^{p(1-s)},\notag\\
\left|(-\Delta)^s_pB_k(\bar x^k)-(-\Delta)^s_pV_\sigma(\bar x^k)\right|
&\le\varepsilon_k C_\delta+C_\sigma\delta^{p(1-s)}.\label{eq30}
\end{align}
The constants here are independent of $k$ for fixed $\sigma,a,\delta$. At the contact point, by \eqref{eq20} and the choice of the perturbation,
\[
w_\lambda(\bar x^k)\le m_k+\varepsilon_k+\theta_\sigma
<a_\sigma+\frac{-\theta_\sigma-a_\sigma}{2}+\theta_\sigma =\frac{a_\sigma+\theta_\sigma}{2}<0.
\]
Thus the sign assumption of the lemma and the reflected inequality yield $H(\bar
x^k)-H_\lambda(\bar x^k)\le0$. Combining \eqref{eq30} with \eqref{eq14},
\begin{equation*}
D_k\le 2d_\sigma+2\varepsilon_kC_\delta+2C_\sigma\delta^{p(1-s)}.
\end{equation*}
Choose $\sigma$ sufficiently small so that \eqref{eq16}, \eqref{eq28}, and $2d_\sigma<L_a/4$
hold. For this fixed $\sigma$, choose $\delta>0$ so that $2C_\sigma\delta^{p(1-s)}<L_a/4$, and finally choose $k$ large so that $2\varepsilon_kC_\delta<L_a/4$. Then $D_k<3L_a/4$, contradicting \eqref{eq29}. Therefore $w_\lambda\ge0$ in $\Omega$.
\end{proof}
% ----------------------------------------
% ----------------------------------------
\section{Moving-plane analysis}
\label{sec3}
In this section, we apply the moving-plane method to establish the monotonicity result stated in Theorem~\ref{thm1}. By Proposition~\ref{propUC}, $u$ is uniformly
continuous in $\Rn$. Consequently, the reflected
function $u_\lambda$ is also uniformly continuous in $\Rn$.

\noindent Before applying Lemma~\ref{lem4}, we first show that the directional limits in \eqref{eq3} imply
\begin{equation}\label{eq31}
f(t)<0 \qquad \text{for all } t\in\R.
\end{equation}
Suppose, on the contrary, that $f(t_0)>0$ for some $t_0\in\R$. Define
\[
v_j(x):=u(x+je_1),
\]
where $e_1=(1,0,\ldots,0)$. By \eqref{eq3}, we have $v_j\to\beta>0$ locally uniformly in $\Rn$ and pointwise in $\Rn$. Since $f$ is increasing and $g$ is nondecreasing, for sufficiently large $j$, in any fixed bounded ball, we have
\[
(-\Delta)^s_p v_j =f(j+x_1)g(v_j) \geq f(t_0)g(\beta/2)>0
\]
in the viscosity sense. Moreover, since $u$ is bounded, the sequence $\{v_j\}$ is uniformly bounded in $\Rn$, so, by dominated convergence, $v_j\to\beta$ also in $\mathcal L_{sp}^{p-1}(\Rn)$, in the weighted $L^{p-1}$ norm. Thus, by
the stability of viscosity supersolutions (see \cite[Proposition 2.10]{Ataei2025}), passing to
the limit as $j\to\infty$, we obtain
\[
0=(-\Delta)^s_p\beta \geq f(t_0)g(\beta/2)>0,
\]
which is a contradiction. Hence $f(t)\leq0$ for all $t\in\R$. Since $f$ is strictly increasing, we obtain \eqref{eq31}. Consequently, by the nondecreasing property of $g$, we have
\[
c_\lambda(x)=-f(x_1)M_\lambda(x)\geq0 \qquad\text{in }\Sigma_\lambda.
\]
%%%%%%%%%%%%%%%%%%%%%%%%%%%%%%%%%%%%%%%%%%%%%%%%%%%%%%%%%%%%%%%%%%%%%%%%%%%%%%%%%%%%%%%%%%
% ----------------------------------------
\medskip
\noindent
\textbf{Proof of Theorem~\ref{thm1}.} To prove that $u$ is nondecreasing in the $x_1$-direction,
it is sufficient to show that
\(
w_\lambda(x)\geq0 ~~\text{in }\Sigma_\lambda
\)
for every $\lambda\in\R$. Following \cite{WangYang2020}, we divide the proof into
three steps, the third being devoted to strict monotonicity when $sp<p-1$.

\medskip
\noindent
\textbf{Step 1.} We first show that, for $\lambda$ sufficiently negative,
\begin{equation}\label{eq32}
w_\lambda(x)\geq0 \qquad\text{in }\Sigma_\lambda.
\end{equation}
Suppose, on the contrary, that
\[
\Omega_\lambda:= \{x\in\Sigma_\lambda:w_\lambda(x)<0\} \neq\emptyset.
\]
As in the proof of Theorem 1.4 in \cite{WangYang2020}, the directional limits in \eqref{eq3}
imply that
\begin{equation}\label{eq33}
w_\lambda(x) =u_\lambda(x)-u(x) \longrightarrow\beta-\alpha>0
\end{equation}
as $x_1\to-\infty$, uniformly in $x'$. Consequently, there exists $b_\lambda<\lambda$ such that
\[
\Omega_\lambda \subset \{x\in\Rn:b_\lambda<x_1<\lambda\}.
\]
Moreover, by \eqref{eq31} and the nondecreasing property of $g$,
\[
c_\lambda(x)=-f(x_1)M_\lambda(x)\geq0 \qquad\text{in }\Omega_\lambda.
\]
Therefore, applying Lemma~\ref{lem4} with $\Omega=\Omega_\lambda$ an open set, since $w_\lambda$ is continuous and $\ell=\lambda-b_\lambda$,
we obtain
\(
w_\lambda(x)\geq0 ~~\text{in }\Omega_\lambda,
\)
which contradicts the definition of $\Omega_\lambda$. Hence \eqref{eq32} holds.
% ----------------------------------------

\medskip
\noindent
\textbf{Step 2.} Starting from \eqref{eq32}, we move the plane $T_\lambda$ to the right as long
as \eqref{eq32} holds. Following \cite{WangYang2020}, we define
\[
\lambda_0:= \sup\{\lambda\in\R: w_\mu(x)\geq0\text{ in }\Sigma_\mu, \ \forall\,\mu\leq\lambda\}.
\]
We claim that $\lambda_0=+\infty$. Suppose, on the contrary, that $\lambda_0<+\infty$. By continuity,
\[
w_{\lambda_0}(x)\geq0 \qquad\text{in }\Sigma_{\lambda_0}.
\]
Since \eqref{eq33} holds for every fixed $\lambda\in\R$ and $c_\lambda(x)\geq0$ in
$\Sigma_\lambda$, the argument in Step 1 remains valid for every $\lambda>\lambda_0$. Thus, by
Lemma~\ref{lem4},
\(
w_\lambda(x)\geq0 ~~\text{in }~\Sigma_\lambda
\)
for every $\lambda>\lambda_0$, which contradicts the definition of $\lambda_0$. Therefore, $\lambda_0=+\infty$, and hence
\[
w_\lambda(x)\geq0 \qquad\text{in }\Sigma_\lambda, \quad\forall\,\lambda\in\R.
\]
Finally, for any $h>0$, taking $\lambda=x_1+h/2$, we obtain
\[
u(x_1+h,x')-u(x_1,x') =w_\lambda(x_1,x')\geq0.
\]
Thus $u$ is nondecreasing in the $x_1$-direction.

\noindent
\textbf{Step 3.} Assume in addition that $sp<p-1$. We prove that
\[
w_\lambda(x)>0\qquad\text{in }\Sigma_\lambda,\quad\forall\,\lambda\in\R.
\]
First, under this additional condition, the fractional $p$-Laplacians of $u$ and $u_\lambda$
are well defined pointwise. Indeed, since $u\in C^1(\Rn)$, for every $x\in\Rn$ there exist
$r>0$ and $C>0$ such that
\[
|J_p(u(x)-u(y))|\le C|x-y|^{p-1}\qquad\text{for }y\in B_r(x).
\]
Consequently,
\[
\int_{B_r(x)}\frac{|J_p(u(x)-u(y))|}{|x-y|^{n+sp}}\,dy
\le C\int_0^r t^{p-2-sp}\,dt
=\frac{Cr^{p-1-sp}}{p-1-sp}< +\infty.
\]
The remaining integral is finite by boundedness of $u$. The same argument applies to $u_\lambda$. This argument is consistent with \cite[Lemma~2.5]{BiswasRoySen}. Moreover, the preceding local estimate is uniform for $x$ in any fixed compact set, by local boundedness of $\nabla u$. Writing the integral in the variable $z=y-x$ and using boundedness of $u$ away from $z=0$, the dominated convergence theorem shows that $(-\Delta)^s_pu$ is continuous. The same holds for $(-\Delta)^s_pu_\lambda$. By symmetry of
the kernel and Fubini's theorem justified by the absolute integrability just proved, locally uniformly in $x$, the weak formulation agrees with integration against these pointwise operators. Since the right-hand sides are continuous, we obtain
\[
(-\Delta)^s_pu(x)=f(x_1)g(u(x)),\qquad
(-\Delta)^s_pu_\lambda(x)=f(x_1^\lambda)g(u_\lambda(x))
\]
at every $x\in\Rn$.

\noindent Suppose, on the contrary, that for some $\lambda\in\R$ there exists $x_0\in\Sigma_\lambda$
such that
\[
w_\lambda(x_0)=\min_{\Sigma_\lambda}w_\lambda=0.
\]
Then $u_\lambda(x_0)=u(x_0)=:b>0$. Using the equation and the strict monotonicity of $f$, we have
\begin{align*}
(-\Delta)^s_pu_\lambda(x_0)-(-\Delta)^s_pu(x_0)
&=\bigl[f(x_{0,1}^\lambda)-f(x_{0,1})\bigr]g(b)\\
&>0,
\end{align*}
where $x_{0,1}^\lambda=2\lambda-x_{0,1}>x_{0,1}$ and $g(b)>0$ by \textbf{(F2)}.
On the other hand, by splitting the integral over $\Sigma_\lambda$ and $\Sigma_\lambda^c$
and making the change of variables $y\mapsto y^\lambda$ in the second integral, we obtain
\begin{align*}
&\frac{(-\Delta)^s_pu_\lambda(x_0)-(-\Delta)^s_pu(x_0)}{C_{n,s,p}}\\
&=\int_{\Sigma_\lambda}
\frac{J_p(b-u_\lambda(y))-J_p(b-u(y))}{|x_0-y|^{n+sp}}\,dy+\int_{\Sigma_\lambda}
\frac{J_p(b-u(y))-J_p(b-u_\lambda(y))}{|x_0-y^\lambda|^{n+sp}}\,dy\\
&=\int_{\Sigma_\lambda}
\bigl[J_p(b-u_\lambda(y))-J_p(b-u(y))\bigr]\times\left(\frac{1}{|x_0-y|^{n+sp}}-
\frac{1}{|x_0-y^\lambda|^{n+sp}}\right)\,dy\le0.
\end{align*}
Indeed, by Step 2, $u_\lambda(y)\ge u(y)$ in $\Sigma_\lambda$, and hence the first factor
in the integrand is nonpositive by monotonicity of $J_p$. The second factor is nonnegative
because $|x_0-y|<|x_0-y^\lambda|$ for $y\in\Sigma_\lambda$, $y\ne x_0$.
This contradicts the strictly positive operator difference obtained from the equation.
Therefore,
\[
w_\lambda(x)>0\qquad\text{for all }x\in\Sigma_\lambda,\quad\forall\,\lambda\in\R.
\]
Finally, for any $h>0$, choosing $\lambda=x_1+h/2$ gives
\[
u(x_1+h,x')-u(x_1,x')=w_\lambda(x_1,x')>0.
\]
Thus $u$ is strictly increasing in the $x_1$-direction whenever $sp<p-1$. This completes the proof of Theorem~\ref{thm1}.
\section{Liouville theorem}
\label{sec4}
\noindent In this section, we establish the Liouville theorem using a first eigenfunction and a weak comparison argument. We follow the approach of \cite[Theorem~1.6]{WangYang2020} and \cite[Theorem~1.3]{WangWu2026}, with a weak comparison argument adapted to the present local weak solution setting.
%%%%%%%%%%%%%%%%%%%%%%%%%%%%%%%%%%%%%%%%%%%%%%%%%%%%%%%%%%%%%%%%%%%%%%%%%%%%%%%%%%%%%%%%%%%%%%%%%%%
\begin{proof}[Proof of Theorem~\ref{thm2}]
Suppose, on the contrary, that $u$ is a positive bounded continuous local weak solution of \eqref{eq1}, which in case \textup{(ii)} is nondecreasing in the $x_1$-direction. Let
\(
M:=\|u\|_{L^\infty(\Rn)}.
\)
For $R>2$, consider the unit ball
\(
B:=B_1(Re_1).
\)
We first produce a constant $\gamma_0>0$, independent of $R$, such that
\begin{equation}\label{eq45}
g(u(x))\geq\gamma_0u(x)^{p-1}\qquad\text{for all }x\in B.
\end{equation}
\noindent\textbf{Case (i).} The function $t\mapsto g(t)/t^{p-1}$ is continuous and positive on $(0,M]$ and, by \textup{(i)}, has positive $\liminf$ as $t\to0^+$. Hence
\[
\gamma_0:=\inf_{0<t\leq M}\frac{g(t)}{t^{p-1}}>0,
\]
and \eqref{eq45} holds on all of $\Rn$.

\noindent\textbf{Case (ii).} Since $u$ is positive and continuous,
\[
m_0:=\min_{|x'|\leq1}u(0,x')>0.
\]
By the monotonicity of $u$, we have
\[
u(x)\geq u(0,x')\geq m_0 \qquad\text{for all }x\in B.
\]
Since $g$ is nondecreasing, it follows that
\[
g(u(x))\geq g(m_0) \geq\gamma_0 u(x)^{p-1},
\]
where
\(
\gamma_0:=\frac{g(m_0)}{M^{p-1}}>0.
\)
In both cases, \eqref{eq45} holds. Let $\phi\in W^{s,p}(\Rn)$ be a nonnegative, nonzero first Dirichlet eigenfunction of $(-\Delta)^s_p$ in $B$, associated with the first eigenvalue $\lambda_1(B)>0$, namely
\[
\begin{cases}
(-\Delta)^s_p\phi=\lambda_1(B)\phi^{p-1} &\text{in }B,\\
\phi=0 &\text{a.e. in }\Rn\setminus B.
\end{cases}
\]
Moreover, $\phi$ is bounded (see \cite[Remark~3.2]{BrascoParini2016}). By translation invariance,
\(
\lambda_1(B)=\lambda_1(B_1(0))=:\lambda_1,
\)
which is independent of $R$. Since $f(t)\to+\infty$ as $t\to+\infty$, we choose $R$ sufficiently large such that
\(
\mu_R:=\gamma_0 f(R-1)>\lambda_1.
\)
Then, since $f(R-1)>0$, for every $x\in B$, we have
\[
f(x_1)g(u(x))\geq f(R-1)\gamma_0 u(x)^{p-1}=\mu_R u(x)^{p-1}.
\]
Hence
\[
(-\Delta)^s_p u\geq\mu_R u^{p-1}\qquad\text{in }B
\]
in the weak sense. Following \cite{WangYang2020,WangWu2026}, define
\[
A:=\operatorname*{ess\,sup}_{x\in B}\frac{\phi(x)}{u(x)},\qquad v(x):=Au(x).
\]
Since $u$ is positive and continuous on $\overline B$ and $\phi$ is bounded and nonzero,
$0<A<+\infty$. By definition, $v\geq\phi$ a.e. in $\Rn$. By the homogeneity of the fractional $p$-Laplacian, in the weak sense in $B$,
\[
(-\Delta)^s_p v=A^{p-1}(-\Delta)^s_p u\geq\mu_R v^{p-1}\geq\mu_R\phi^{p-1}.
\]
Since $\mu_R>\lambda_1$, choose $\tau\in(0,1)$ such that $\tau^{p-1}\mu_R\geq\lambda_1$, and set $v_\tau:=\tau v$. Then
\begin{align*}
(-\Delta)^s_p v_\tau
=\tau^{p-1}(-\Delta)^s_p v\geq\tau^{p-1}\mu_R\phi^{p-1}\geq\lambda_1\phi^{p-1}=(-\Delta)^s_p\phi
\end{align*}
in the weak sense in $B$. Moreover, $v_\tau\geq\phi=0$ a.e. outside $B$.
We thus have
\begin{equation}\label{eq34}
\begin{cases}
(-\Delta)^s_p v_\tau\geq(-\Delta)^s_p\phi &\text{in }B,\\
v_\tau\geq\phi &\text{a.e. in }\Rn\setminus B.
\end{cases}
\end{equation}
We apply the weak comparison principle. Set
$\eta=(\phi-v_\tau)^+$. Choose
$0\leq\chi\in C_c^\infty(\Rn)$ with
$\chi\equiv1$ in a neighborhood of $\overline B$.
Since $v_\tau\in W_{\rm loc}^{s,p}(\Rn)$, we have
$\chi v_\tau\in W^{s,p}(\Rn)$ and hence
$\eta=(\phi-\chi v_\tau)^+\in W^{s,p}(\Rn)$.
Since $\eta=0$ a.e. outside $B$, by inward dilation and mollification, there exists a sequence $0\leq\eta_j\in C_c^\infty(B)$ such that
$\eta_j\to\eta$ in $W^{s,p}(\Rn)$. The local Sobolev regularity and bounded tails of
$v_\tau$ and $\phi$ imply that $\eta$ is an
admissible test function in \eqref{eq34}. Since $\eta\geq0$, testing the weak inequalities with $\eta$, we obtain
\begin{align*}
0\geq \frac{C_{n,s,p}}{2}\iint_{\Rn\times\Rn}
\big[J_p(\phi(x)-\phi(y))
-J_p(v_\tau(x)-v_\tau(y))\big]\times\frac{\eta(x)-\eta(y)}
{|x-y|^{n+sp}}\,dx\,dy.
\end{align*}
To estimate the integrand, set $a=\phi(x)-\phi(y)$, $b=v_\tau(x)-v_\tau(y)$ and $h=\phi-v_\tau$. Then $a-b=h(x)-h(y)$ and $\eta=h^+$. By the monotonicity and $1$-Lipschitz property of $t^+$, the differences $a-b$ and $\eta(x)-\eta(y)$ have compatible signs and $|\eta(x)-\eta(y)|\leq|a-b|$. Hence, by Lemma~\ref{lem3},
\begin{align*}
[J_p(a)-J_p(b)](\eta(x)-\eta(y))
&\geq C_p|a-b|^{p-1}|\eta(x)-\eta(y)|\\
&\geq C_p|\eta(x)-\eta(y)|^p.
\end{align*}
Consequently, we obtain
\[
0\geq c\iint_{\Rn\times\Rn}
\frac{|\eta(x)-\eta(y)|^p}
{|x-y|^{n+sp}}\,dx\,dy\geq0{\color{red}.}
\]
It follows that $\eta$ is constant a.e.; since $\eta=0$ outside $B$, $\eta=0$ a.e. in $\Rn$. Consequently,
$\phi\leq v_\tau=\tau Au$ a.e. in $B$.
Dividing by $u>0$ and taking the essential supremum,
we obtain
\[
A\leq\tau A<A,
\]
a contradiction to $0<A<+\infty$. This completes the proof.
\end{proof}
%%%%%%%%%%%%%%%%%%%%%%%%%%%%%%%%%%%%%%%%%%%%%%%%%%%%%%%%%%%%%%%%%%%%%%%%%%%%%%%%%%%%%%%%%%%%%%%%%%%%%%%%%%%%%%%%

% ----------------------------------------

% ----------------------------------------
\section*{Declarations}
\noindent\textbf{Ethical Approval.}
Not applicable.

\medskip
\noindent\textbf{Competing interests.}
The author declares that there are no competing interests.

\medskip
\noindent\textbf{Availability of data and materials.}
Data sharing is not applicable to this article as no new data were created or analyzed in this study.

\section*{Acknowledgements}
\noindent
The author gratefully acknowledges the financial support received through the Institute Postdoctoral Fellowship at the Indian Institute of Science Education and Research (IISER) Pune. The author also thanks
Professor Anup Biswas for his valuable suggestions, guidance and helpful discussions.

%%%%%%%%%%%%%%%%%%%%%%%%%%%%%%%%%%%%%%%%%%%%%%%%%%%%%%%%%%%%%%%%%%%%%%%%%%%%%%%%%%%%%%%%%%%%%%%%%%%%%%%%%%%%%%%%%%%%%%%%%%%%%%%%%%%%%%%%%%%%

\vspace{2cm}

\end{document}